\documentclass[10pt]{article}

\usepackage[utf8]{inputenc}
\usepackage[english]{babel}
\usepackage[usenames, dvipsnames]{xcolor}
\usepackage{dsfont}
\usepackage{amsfonts}
\usepackage{amsthm}
\usepackage{amssymb}
\usepackage{mathtools}
\usepackage{bbm}
\usepackage{thmtools}
\usepackage{cleveref}
\usepackage{leftindex}
\usepackage[margin=0.25in]{geometry}
\usepackage{pgfplots}
\usepackage{scalerel}

\long\def\/*#1*/{}

\newcommand{\R}	{\mathbb{R}}
\newcommand{\Rd}{\R^d}
\newcommand{\N}	{\mathbb{N}}

\newcommand{\one}{\mathbbm{1}}
\newcommand{\folge}[3][\N]{({#2}_{#3})_{{#3}\in {#1}}}
\newcommand{\subfolge}[4][\N]{({#2}_{{#3}_{#4}})_{{#4}\in {#1}}}

\newcommand{\intr}{\int\limits_\R}
\newcommand{\intrd}{\int_{\R^d}}
\newcommand{\intx}{\int_X}
\newcommand{\ra}{\rightarrow}
\newcommand{\Ra}{\Rightarrow}
\newcommand{\La}{\Leftarrow}
\newcommand{\xr}[2][]{\xlongrightarrow[#1]{#2}}

\newcommand{\toinf}{\ra\infty}
\newcommand{\ntoinf}[1][n]{,\quad #1\toinf}

\newcommand{\abs}[1]{\left| #1 \right|}

\newcommand{\norm}[1]{\left\Vert #1 \right\Vert}

\newcommand{\supp}{\text{supp}}

 \newcommand{\cv}{\xr{v}}
 
 \newcommand{\cupv}{\xr[\varphi-\rm{unif}]{v}}
 \newcommand{\pnorm}[1]{\norm{#1}_\varphi}
 
 \newcommand{\dd}{{\rm{d}}}
 \newcommand{\temp}[1]{\textcolor{blue}{#1}}

 \renewcommand{\mathring}[1]{\overset{\scalerel*{\circ}{#1}}{#1}}

\theoremstyle{definition}
\newtheorem{definition}{Definition}[section]
\crefname{definition}{definition}{definitions}
\Crefname{definition}{Definition}{Definitions}
\newtheorem{example}[definition]{Example}
\crefname{example}{example}{examples}
\Crefname{example}{Example}{Examples}
\newtheorem{remark}[definition]{Remark}
\crefname{remark}{remark}{remarks}
\Crefname{remark}{Remark}{Remarks}
\theoremstyle{plain}
\newtheorem{theorem}[definition]{Theorem}
\crefname{theorem}{theorem}{theorems}
\Crefname{theorem}{Theorem}{Theorems}
\newtheorem{corollary}[definition]{Corollary} 
\crefname{corollary}{corollary}{corollaries}
\Crefname{corollary}{Corollary}{Corollaries}
\newtheorem{lemma}[definition]{Lemma}
\crefname{lemma}{lemma}{lemmata}
\Crefname{lemma}{Lemma}{Lemmata}

\crefname{proposition}{proposition}{propositions}
\Crefname{proposition}{Proposition}{Propositions}

\usepackage{setspace}

\begin{document}
\renewcommand{\bibname}{References}
\begin{center}
    
\begin{huge}
    Decomposition of vaguely converging sequences of signed measures
\end{huge}
\vspace{0.2cm}
\\Michael Stan\v ek\footnote{Institute of Mathematical Finance, Ulm University, Ulm, Germany\\
michael.stanek@uni-ulm.de}\\
\vspace{0.2cm}
\vspace{0.5cm}
\end{center}

We find a novel characterization for vague convergence of signed measures using a decomposition of the sequence into a part which vanishes asymptotically on all compact sets and a part which converges uniformly in some sense, and find novel connections between weak and vague convergence of signed measures and convergence in certain Wasserstein metrics.

\section{Introduction}
For a sequence $\folge{\mu}{n}$ of finite signed measures on some separable complete uniformly locally compact metric space $X$, equipped with the Borel $\sigma$-algebra, weak convergence to some finite signed measure $\mu$ is usually defined by convergence
\begin{equation}
    \label{eq:intconv2}
    \lim_{n\toinf}\intx f\dd\mu_n=\intx f\dd\mu
\end{equation}
for all continuous bounded real-valued functions $f$. Another common notion of convergence is vague convergence, which is most commonly defined by \cref{eq:intconv2} holding for all continuous real-valued functions with compact support. Clearly, weak convergence implies vague convergence. Moreover, it is well-known that $\mu_n$ converges weakly to $\mu$ if and only if the sequence converges vaguely to $\mu$ and is uniformly tight, i.e. for all $\varepsilon>0$ there exists some compact set $K$ such that $\abs{\mu_n}(X\setminus K)\leq \varepsilon$ for all $n\in\N$, see \cite[Prop. 2.4]{herdegen2022vague}. Here, $\abs{\mu_n}$ denotes the total variation measure of $\mu_n$. If the $\mu_n$ and $\mu$ are probability measures, weak convergence and vague convergence are equivalent.


One major difference between vague and weak convergence is that while weak convergence implies that $\mu_n(X)\ra\mu(X)$, this is not necessarily true for vague convergence - for example, the Dirac measure at $x\in\R$ converges vaguely to the zero measure as $x\toinf$. We see that vaguely converging sequences can contain some ''pathologically non-tight'' parts, which vanish on compact sets since they ''move to infinity'', and can be arbitrarily large in absolute value without preventing vague convergence, and can cause the total mass of the limit to differ from the limit of the sequence of total masses. We address the question, whether these pathologically non-tight parts could be isolated from a vaguely converging sequence such that the rest converges in some stronger sense. It turns out, that here signed measures behave differently than nonnegative measures: by our results, a sequence of nonnegative measures is vaguely convergent to some finite nonnegative measure if and only if it is the sum of a weakly converging sequence and a sequence which vanishes asymptotically on all compact sets, i.e. $\lim_{n\toinf}\abs{\mu_n}(K)=0$ for the second summand for all compact sets $K$. In this case, the ''pathologically non-tight'' part is isolated in the sequence vanishing at compact sets, which allows the remainder to converge weakly. The same characterization does however not hold for signed measures. For signed measures, one needs to consider some specific uncountable family of norms which is closely related to the Wasserstein metric. Then a sequence of signed measures converges vaguely if and only if for each of these norms it is the sum of a sequence which converges in the given norm and a sequence which vanishes asymptotically on all compact sets. Here, in general the sequences need to be chosen depending on the norm.
These results give novel characterisations of weak and vague convergence of signed measures. In the case of nonnegative measures, they allow to extract the part of a vaguely converging sequence which prevents weak convergence without changing the limit, and we show that the same result is in general not possible for signed measures.

Moreover, we find novel characterizations of weak convergence of signed measures in terms of convergence in Wasserstein metrics. For nonnegative measures, it is well known that weak convergence is metrized by the Wasserstein norm, while for signed measures weak convergence is known not to be metrizable. We however find two other characterizations related to Wasserstein norms: a sequence of finite signed measures converges weakly if and only if it is tight and converges in all norms in some family of Wasserstein-related norms, or alternatively if and only if it converges in some family of Wasserstein-related norms weighted by functions with compact sublevels.

\section{Notation and preliminaries}
\label{c:notation}
Throughout this paper, let $(X,\rho)$ be a separable, complete and uniformly locally compact metric space, unless noted differently. With uniform local compactness we mean that there exists some $r>0$ such that all closed balls of radius at most $r$ are compact, independent from their center. Examples of $X$ include the Euclidean Space $\Rd$ and at most countable discrete spaces. Further, unless noted differently, $\folge{\mu}{n}$ always denotes a sequence of finite signed Borel measures on $X$ and $\mu$ a finite signed Borel measure on $X$. With a \grqq (signed) measure\grqq, we always mean a finite (signed) Borel measure. For $x\in X$, we denote the Dirac measure at $x$ by $\delta_x$.

We denote the supremum norm by $\norm{\cdot}_\infty$. By $\norm{\cdot}_{var}$ we denote the total variation norm of signed measures. With $\mu^+,\mu^-$ and $\abs{\mu}$ we denote the positive part, negative part (with respect to the Hahn-Jordan decomposition) and total variation of a signed measure $\mu$, i.e. $\mu=\mu^+-\mu^-$, $\abs{\mu}=\mu^++\mu^-$ and $\norm{\mu}_{var}=\abs{\mu}(X)$. For a measurable function $f:X\ra\R$, we denote by $f\mu$ the measure with density $f$ with respect to $\mu$. By the support of a signed measure we mean the set of all $p\in X$ such that each open neighbourhood of $p$ has strictly positive measure in variation, i.e. $\abs{\mu}(N_p)>0$ for each open neighbourhood $N_p$ of $p$. We denote the interior of a set $K$ by $\mathring K$, its closure by $\overline{K}$ and its complement $X\setminus K$ by $K^c$. The open ball of radius $r$ centered at $x$ is denoted by $B_r(x)$. $\overline{B_r}(x)$ denotes the closed ball of radius $r$ centered at $x$, while $\overline{B_r(x)}$ denotes the closure of $B_r(x)$. For $x\in X$ and $K\subset X$, we define $\rho(x,K)\coloneqq\inf_{y\in K}\rho(x,y)$. If $K$ is compact, then this infimum is attained, i.e. is a minimum. We say that a sequence of signed measures is \emph{uniformly tight} if for each $\varepsilon>0$ there exists some compact $K\subset X$ such that $\abs{\nu_n}(K^c)<\varepsilon$ for all $n\in\N$.

Let $D$ be the set of all continuous, monotonically increasing and concave functions from $[0,\infty)$ to $[0,\infty)$ such that $\varphi(0)=0$, $\norm{\varphi}_\infty =1$ and hence $\varphi(x)>0$ for some and hence all $x>0$.
Let $C(X), C_b(X)$ and $C_c(X)$ denote the set of continuous respectively continuous and bounded respectively continuous and compactly supported functions from $X$ to $\R$. For $\varphi\in D$,  let
$$C^\varphi(X)\coloneqq\left\{f\in C(X):\sup_{x,y\in X, x\neq y}\frac{\abs{f(x)-f(y)}}{\varphi(\rho({x,y}))}<\infty\right\},$$
$$C_c^\varphi(X)\coloneqq C^\varphi(X)\cap C_c(X),$$
$$C_0(X)\coloneqq\overline{C_c(X)},$$
where the closure of $C_c(X)$ is taken with relation to $\norm\cdot_\infty$.
A seminorm can be defined on $C^\varphi(X)$ by 
$$\pnorm{f}=\sup_{x,y\in X, x\neq y}\frac{\abs{f(x)-f(y)}}{\varphi(\rho({x,y}))},$$
which is not a norm on $C^\varphi$, since $\pnorm{f}=0$ for any constant function $f$. It is, however, a norm on $C_c^\varphi(X)$.

\begin{remark}
\label{rem:vag1}
\begin{enumerate}
\item By concavity and $\varphi(0)=0$
\begin{align*}
    \varphi(a)+\varphi(b)&\geq \frac{a}{a+b}\varphi(a+b)+\frac{b}{a+b}\varphi(0)+\frac{b}{a+b}\varphi(a+b)+\frac{a}{a+b}\varphi(0)\\
    &=\varphi(a+b),
\end{align*}
i.e. functions in $D$ are subadditive.
\item For any $f\in C^\varphi(X)$ and fixed $x_0\in X$, we have $f(y)\leq f(x_0)+\norm{f}_\varphi\varphi(\rho({y,x_0}))$ for all $y\in X$ and thus $\norm{f}_\infty\leq\abs{f(x_0)}+\norm{f}_\varphi<\infty$, i.e. all functions in $C^\varphi(X)$ are already bounded. Clearly, all functions in $C^\varphi(X)$ are also uniformly continuous, and for each $f\in C^\varphi$ its modulus of continuity $\tilde{\varphi}$ satisfies $\limsup_{x\searrow 0}\frac{\tilde\varphi(x)}{\varphi(x)}<\infty$.

If $X$ is not compact, then for any $\varphi\in D$ and $f\in C_c^\varphi(X)$, even $\norm{f}_\infty\leq\norm{f}_\varphi$ as there exists some $y\in X$ with $f(y)=0$ and hence $\abs{f(x)}=\abs{f(x)-f(y)}\leq\norm{f}_\varphi\varphi(\rho({x,y}))\leq\norm{f}_\varphi$ for all $x\in X$. 

\item We have seen that elements of $C^\varphi(X)$ are uniformly continuous and bounded. Conversely, if $f:X\ra\R$ is bounded and uniformly continuous, then it admits a bounded concave modulus of continuity $\varphi$, see \cite[Chapter 2, Lemma 6.1]{devore1993constructive}, so that $f\in C^\varphi(X)$. Since, for each $a>0$, $f\in C^{\varphi}(X)$ if and only if $f\in C^{a\varphi}(X)$, we can assume that $\norm{\varphi}_\infty=1$. Hence
$$\bigcup_{\varphi\in D}C^\varphi(X)=\{f:X\ra\R, f \text{ is uniformly continuous and bounded}\}$$
and similarly
$$\bigcup_{\varphi\in D}C_c^\varphi(X)=C_c(X).$$
In particular, we do not loose uniformly continuous and bounded functions by restricting the moduli of continuity to elements of $D$.
The restriction to $\varphi\in D$ however helps using norms similar to the Wasserstein-metric (often also called the Kantorovich-Rubinstein metric, as Kantorovich and Rubinstein studied it already before Vaser\v ste\u\i n) and makes some proofs more elegant, since then $\varphi\circ \rho$ is a bounded metric on $X$.

\item Each locally compact, complete and separable (and hence by e.g. \cite[Cor. 5.4]{abels2011proper} $\sigma$-compact) metric space allows a metric with regards to which it is uniformly locally compact and which induces the same topology, see \cite[Thm. 1]{williamson1987constructing}. Hence the requirement that $(X,\rho)$ is uniformly locally compact is stronger than the more common notion of local compactness only as a restriction to the metric $\rho$ and not to the induced topology. An example of a locally compact separable complete metric space which is not uniformly locally compact, and topologically homeomorphic to the countable infinite discrete space, is given in \cite[Ex. 15]{garrido2014new}.
\end{enumerate}
\end{remark}

Another important fact for us is that it's possible to cut a $\varphi$-continuous function off while controlling its $\varphi$-norm.

\begin{lemma}
\label{lemma:phicutoff}
    Let $r>0$ be such that all closed balls in $X$ of radius at most $r$ are compact. Let $f\in C^\varphi(X)$ and $K\subset X$ be compact. Then there exists some $g\in C_c^\varphi(X)$ such that $f\equiv g$ on $K$, $\norm{g}_\infty\leq\norm{f}_\infty$ and $\norm{g}_\varphi\leq \norm{f}_\varphi+\frac{\norm{f}_\infty}{\varphi(r/2)}$.
\end{lemma}
\begin{proof} If $K=\emptyset$ or $X$ is compact, then the statement is trivial. Otherwise, let $\tilde K=\{x\in X:\rho(x,K)\leq r/2\}$. Since $K$ is compact, and $\bigcup_{x\in K}B_{r/2}(x)$ is an open covering of $K$, there exists some finite subset $L\subset K$ such that $K\subset\bigcup_{x\in L}B_{r/2}(x)$. But then by the triangle inequality $\tilde K\subset \bigcup_{x\in L}\overline{B_r(x)}$. Hence $\tilde K$ is compact as a closed subset of a finite union of compact sets. Now define $h:X\ra\R$ by 
$$h(x)=\max\left(0,1-\frac{\varphi(\rho(x,K))}{\varphi(r/2)}\right). 
$$
Then $h(x)=1$ if $x\in K$, $h(x)=0$ if $x\in \tilde K^c$, $h(x)\in [0,1)$ if $x\in \tilde K\setminus K$, and $h\in C_c^\varphi(X)$ with $\norm{h}_\varphi\leq\frac{1}{\varphi(r/2)}$ and $\norm{h}_\infty=1$.

\/*Nebenrechnung: 
\begin{align*}
    \varphi(\min_{y\in K}d(x,y))-\varphi(\min_{\tilde y\in K}d(z,\tilde y))\leq \varphi(d(x,y)-d(z,\tilde y))\leq \varphi(d(x,\tilde y)-d(z,\tilde y))\leq \varepsilon(d(x,y))
\end{align*}*/
Now $g\coloneqq f\cdot h$ has compact support, $\norm{g}_\infty\leq\norm{f}_\infty$ and
\begin{align*}
    \abs{f(x)h(x)-f(y)h(y)}&=\abs{f(x)h(x)-f(y)h(x)+f(y)h(x)-f(y)h(y)}\\
    &\leq \norm{f}_\varphi\norm{h}_\infty \varphi(\rho({x,y}))+\norm{f}_\infty\norm{h}_\varphi \varphi(\rho({x,y}))\\
    &\leq\left(\norm{f}_\varphi+\frac{\norm{f}_\infty}{\varphi(r/2)}\right)\varphi(\rho({x,y})),
\end{align*}
i.e. $g\in C_c^\varphi(X)$ with 
$\norm{g}_\varphi\leq \norm{f}_\varphi+\frac{\norm{f}_\infty}{\varphi(r/2)}$.
    \end{proof}

\begin{definition}
    \begin{enumerate}
        \item We say that $\folge{\mu}{n}$ converges to $\mu$ \emph{vaguely} and write $\mu_n\cv\mu$, if
        \begin{equation}
            \label{eq:intconv}
            \lim_{n\toinf}\intx f\dd\mu_n=\intx f\dd\mu
        \end{equation}
        for all $f\in C_c(X)$.
        \item We say that $\folge{\mu}{n}$ converges to $\mu$ \emph{weakly}, if \Cref{eq:intconv} holds for all $f\in C_b(X)$.
        \item Let $\varphi\in D$. We say that $\folge{\mu}{n}$ converges to $\mu$ \emph{uniformly} $\varphi$\emph{-vaguely} and write $\mu_n\cupv\mu$, if \Cref{eq:intconv} holds for all $f\in C_c^\varphi(X)$ and is uniform in the following way: for all $\varepsilon>0$ there exists $N_0\in \N$ such that $\abs{\intx f\dd\mu_n-\intx f\dd{\mu}}<\varepsilon$ for all $n>N_0$ and all $f\in C_c^\varphi(X)$ with $\pnorm{f}\leq1$ and $\norm{f}_\infty\leq 1$. This means that 
        $$\lim_{n\toinf}\sup_{\substack{f\in C_c^\varphi(X)\\\norm{f}_\varphi\leq 1\\\norm{f}_\infty\leq 1}}\abs{\intx f\dd(\mu-\mu_n)}=0,$$
        i.e. the convergence
        $$\frac{\intx f\dd\mu_n}{\max({\norm{f}_\varphi,\norm{f}_\infty})}\ra\frac{\intx f\dd\mu}{\max({\norm{f}_\varphi,\norm{f}_\infty})}$$
        is uniform with respect to $f$ in $C_c^\varphi(X)$. If $X$ is not compact, then $\norm{f}_\infty\leq\norm{f}_\varphi$ and hence the condition $\norm{f}_\infty\leq 1$ can be dropped. 
    \end{enumerate}
\end{definition}

Clearly, convergence of $\mu_n$ to $\mu$ is equivalent to convergence of $\mu_n-\mu$ to $0$ for all these types of convergence. Their limits are unique, see for example \cite[Lemma 6]{dudley1966convergence}, noting that $C^\varphi(X)$ already contains all bounded Lipschitz-continuous functions. 

\begin{remark}
\label{rem:vag2}
    Assume that $X$ is not compact. Let $r$ be such that all closed balls of radius at most $r$ are compact. Let $\varphi\in D$ and $f\in C^\varphi(X)$ with $\norm{f}_\infty\leq 1$ and $\mu$ be a finite signed measure. Since finite measures on separable complete metric spaces are regular, for any $\varepsilon>0$ there exists some compact set $K\subset X$ such that $\abs\mu(X \setminus K)<\varepsilon$. By \Cref{lemma:phicutoff} there exists some $g\in C_c^\varphi(X)$ such that $g\equiv f$ on $K$ and $\norm{g}_\infty\leq\norm{f}_\infty$ as well as $\norm{g}_\varphi\leq\norm{f}_\varphi+\frac{1}{\varphi(r/2)}$. Then
    \begin{align*}
        \abs{\intx g\dd\mu}&\geq\abs{\int_K g\dd\mu}-\abs{\int_{K^c}g\dd\mu}\\
        &\geq \abs{\intx f\dd\mu}-\abs{\int_{K^c}f\dd\mu}-\abs{\int_{K^c}g\dd\mu}\\
    &\geq \abs{\intx f\dd\mu}-\varepsilon\norm{f}_\infty-\varepsilon\norm g_\infty\\
    &\geq\abs{\intx f\dd\mu}-2\varepsilon\norm f_\infty,
    \end{align*}
    thus 
    \begin{align*}
    \sup_{\substack{f\in C_c^\varphi(X)\\\norm{f}_\varphi\leq 1}}\abs{\intx f\dd(\mu-\mu_n)}&\leq \sup_{\substack{f\in C^\varphi(X)\\\norm{f}_\varphi\leq 1\\\norm{f}_\infty\leq 1}}\abs{\intx f\dd(\mu-\mu_n)}\\
    &\leq\sup_{\substack{g\in C_c^\varphi(X)\\\norm{g}_\varphi\leq 1+\frac{1}{\varphi(r/2)}}}\abs{\intx g\dd(\mu-\mu_n)}\\
    &\leq \left(1+\frac{1}{\varphi(r/2)}\right)\sup_{\substack{g\in C_c^\varphi(X)\\\norm{g}_\varphi\leq 1}}\abs{\intx g\dd(\mu-\mu_n)}.
    \end{align*}
    Hence, uniform $\varphi$-vague convergence is also equivalent to 
    \begin{equation}
    \label{eq:unifweakconv}
    \lim_{n\toinf}\sup_{\substack{f\in C^\varphi(X)\\\norm{f}_\varphi\leq 1\\\norm{f}_\infty\leq 1}}\abs{\intx f\dd(\mu-\mu_n)}=0
    \end{equation}
     and we could as well call it uniform $\varphi$-weak convergence. 
     
     If $X$ is compact, this result holds as well and is trivial.
\end{remark}

\begin{remark}
\label{rem:loosevague}
\begin{enumerate}
    \item In \Cref{rem:vag2}, our general assumption that $X$ is uniformly locally compact is necessary. Assume that $X$ was not uniformly locally compact. Then there exists some sequence $\folge{x}{n}$ such that $\overline{B_{1/n}}(x_n)$ is not compact for all $n\in\N$. If $f\in C_c^\varphi(X)$ with $\norm{f}_\varphi\leq 1$, then the support of $f$ cannot contain $\overline{B_{1/n}}(x_n)$ for any $n\in\N$, and hence $\abs{f(x_n)}\leq\varphi(1/n)$ for all $n\in\N$. Thus $\abs{\intx f\dd((\varphi(1/n))^{-1/2}\delta_{x_n})}\leq(\varphi(1/n))^{1/2}$. It follows that $\left((\varphi(1/n))^{-1/2}\delta_{x_n}\right)_{n\in\N}$ converges uniformly $\varphi$-vaguely to $0$, even though $\intx 1\dd((\varphi(1/n))^{-1/2}\delta_{x_n})=(\varphi(1/n))^{-1/2}$ does not converge and hence the sequence of signed measures does not converge weakly or ''uniformly $\varphi$-weakly''.
    \item Sometimes, vague convergence is also defined using $C_0(X)$ instead of $C_c(X)$. For probability measures on proper (i.e. all closed balls are compact, regardless of their radius) metric spaces $X$, these definitions (and weak convergence) are equivalent. In the more general setting, they differ. More precisely, 
    \Cref{eq:intconv} holds for all $f\in C_0(X)$ if and only if $\mu_n$ converges to $\mu$ vaguely and is uniformly bounded in variation, while vaguely converging sequences need to be bounded in variation only locally, i.e. on compacta, see \Cref{lemma:vaguebounded}. This relation has for example been noted for $X=\R$ in \cite[Def. 1.58]{ambrosio2000functions}. An example for a sequence of signed measures converging vaguely to $0$, but not satisfying \cref{eq:intconv} for all $f\in C_0(X)$ is given by $\mu_n=n\delta_n$ in $X=\R$ with the Euclidean metric.
    \end{enumerate}
\end{remark}

\subsection*{Wasserstein distances}
In $(X,\rho)$, the Wasserstein-1 metric between two nonnegative Borel measures $\mu$ and $\eta$ with $\mu(X)=\eta(X)$ is commonly defined as
$$\omega(\mu,\eta)\coloneqq\inf_{\nu\in\Gamma(\mu,\eta)}\int_{X^2}\rho(x,y)\dd\nu(x,y),$$
where $\Gamma(\mu,\eta)$ is the set of all couplings of $\mu$ and $\eta$, i.e. the set of all nonnegative Borel measures $\nu$ on $X^2$ such that $\nu(A\times X)=\mu(A)$ and $\nu(X \times A)=\eta(A)$ for all $A\in B(X)$. One famous result regarding the Wasserstein metric is the Kantorovich-Rubinstein duality (see e.g. \cite{EDWARDS2011387}, Theorem 4.1), which states that 
\begin{equation}
\label{eq:duality2}
    \omega(\mu,\eta)=\sup_{\substack{\norm{f}_{\text{Lip}}\leq 1}}\abs{\intx f\dd\mu-\intx f\dd\eta}
\end{equation}
where the Lipschitz-norm is defined as $\norm{f}_{\text{Lip}}=\sup_{x,y\in X}\frac{\abs{f(x)-f(y)}}{\rho(x,y)}$ and the supremum is taken over all Lipschitz-continuous functions.

Now for each $\varphi\in D$, also $\varphi\circ\rho$ is a metric on $X$ as $\varphi(0)=0$, $\varphi(x)>0$ for all $x>0$ and $\varphi$ is subadditive. The set of all Lipschitz-continuous functions in $(X,\varphi\circ\rho)$ is then exactly the set $C^\varphi$ in $(X,\rho)$. For any finite signed measure $\mu$ with $\mu(X)=0$, we can define 
$$\norm{\mu}_\varphi\coloneqq\inf_{\nu\in\Gamma(\mu^+,\mu^-)}\int_{X^{2}}\varphi(\rho(x,y))\dd\nu(x,y),$$
which in the metric space $(X,\varphi\circ\rho)$ is the Wasserstein-1 distance $\omega(\mu^+,\mu^-)$ between the positive and the negative part of $\mu$ . One can then easily check with \Cref{eq:duality} below that $\norm{\cdot}_\varphi$ indeed defines a norm on the space of all finite signed measures with $\mu(X)=0$.
Since $\norm{\varphi}_\infty= 1$ and $\Gamma(\mu^+,\mu^-)$ is always nonempty, 
$\norm{\mu}_\varphi\leq\mu^+(X)=\mu^-(X)=\norm{\mu}_{var}/2<\infty$. By \Cref{eq:duality2}, we then have
\begin{equation}
\label{eq:duality}
\norm{\mu}_\varphi=\sup_{\substack{f\in C^\varphi(X) \\ \norm{f}_\varphi\leq 1}}\abs{\int f\dd\mu}.
\end{equation}

\begin{remark}
\label{rem:wasserstein_unifvague_convergence}
    If $\mu_n(X)=\mu(X)$, we can drop the condition $\norm{f}_\infty\leq 1$ in \Cref{eq:unifweakconv} by replacing any $f\in C^\varphi(X)$ by $f-f(x_0)$ for some $x_0\in X$. Hence, if $\mu_n(X)=\mu(X)$ for all $n\in\N$, then convergence of $\mu_n$ to $\mu$ in $\norm{\cdot}_\varphi$ is equivalent to uniform $\varphi$-vague convergence of $\mu_n$ to $\mu$. 
    If not $\mu_n(X)=\mu(X)$ for all $n\in\N$, it follows from the equivalence of uniform $\varphi$-vague convergence to \Cref{eq:unifweakconv}, considering $f\equiv 1$, that $\mu_n(X)\ra\mu(X)$ as $n\toinf$ if $\mu_n$ converges $\varphi$-uniformly vaguely to $\mu$. Hence, for any $x_0\in X$, $\varphi$-vague convergence of $\mu_n$ to $\mu$ is equivalent to $\mu_n-(\mu(X)-\mu_n(X))\delta_{x_0}$ converging to $\mu$ in $\norm\cdot_\varphi$. Here, we need to add $(\mu(X)-\mu_n(X))\delta_{x_0}$ because classically the Wasserstein metric is only defined for measures of equal total mass. Multiple generalizations of the Wasserstein metric to measures of different mass exist, which would allow us to speak of convergence of $\mu_n$ to $\mu$ in $\norm\cdot_\varphi$, see e.g. \cite{sejourne2023unbalanced}, but for us the most simple variant of substracting exceeding mass in the form of an atom at some arbitrary fixed $x_0\in X$ already suffices.
\end{remark}

\section{Auxiliary results}
We give a few results which are mainly needed for proving the main results in Chapter 4.
\begin{lemma}
    \label{lemma:vaguebounded}
    \begin{enumerate}
    \item \Cref{eq:intconv} holds for all $f\in C_0(X)$ if and only if it holds for all $f\in C_c(X)$ and $\folge{\mu}{n}$ is uniformly bounded in variation.

    
    \item If \Cref{eq:intconv} holds for all $f\in C_c(X)$, i.e. $\mu_n$ converges vaguely to $\mu$, then $\folge{\mu}{n}$ is locally uniformly bounded in total variation, i.e. $\sup_{n\in\N}\abs{\mu_n}(K)<\infty$ for all compact sets $K$.
    
    \end{enumerate}

\end{lemma}
\begin{proof}
   $(i)$: Using the uniform boundedness principle, identifying $\mu$ with the operator $C_0(X)\ra\R$, $f\mapsto\intx fd\mu$ whose operator norm is $\norm{\mu}_{var}$, we see that $\folge{\mu}{n}$ has to be uniformly bounded in variation if \Cref{eq:intconv} holds for all $f\in C_0(X)$. This implies the ''only if'' part in $i)$. Conversely, the ''if'' part follows from the density of $C_c(X)$ in $C_0(X)$ with relation to the supremum norm, as for $f\in C_0(X)$ and $\tilde f\in C_c(X)$
   $$\abs{\intx f\dd(\mu_n-\mu)}\leq \abs{\intx \tilde f\dd(\mu_n-\mu)}+\norm{f-\tilde f}_\infty\norm{\mu_n-\mu}_{var}.$$
   

    $(ii)$: Assume that $\mu_n$ converges vaguely to $\mu$. Let $K$ be compact. As in the proof of \Cref{lemma:phicutoff}, there exists some $r>0$ such that $\tilde K\coloneqq\{x\in X:\rho(x,K)\leq r\}$ is compact. Then $\overline{\tilde K^c}$ is closed and disjoint from $K$, hence by Urysohn's lemma there exists some function $f\in C_c(X)$ such that $f(x)=1$ for all $x\in K$. 
    Now for any $g\in C_b(X)$, clearly $f\cdot g\in C_c(X)$. But then 
    $$\intx g\dd(f\mu_n)=\intx gf\dd\mu_n\ra\intx gf\dd\mu=\intx g\dd(f\mu)$$
    as $n\toinf$ due to the vague convergence of $\mu_n$ to $\mu$. This implies that the sequence $\left(f\mu_n\right)_{n\in\N}$ is weakly converging to $f\mu$ and hence uniformly bounded in variation by $(i)$. As $\abs{\mu_n}(K)=\abs{f\mu_n}(K)\leq\abs{f\mu_n}(X)$, and $K$ was arbitrary, $(ii)$ follows. 

\end{proof}

\/*
\begin{lemma}
\label{lemma:loosevague}
    $\lim_{n\toinf}\intrd f\dd\mu_n=\intrd f\dd\mu$ for all $f\in C_0(\Rd)$ if and only if $\mu_n$ converges to $\mu$ vaguely and is uniformly bounded in variation.\\
    (Dann müsste noch $C_0(\Rd)$ und uniform boundedness in variation in die Notations rein, diese beiden Lemmata wären prinzipiell Teile der multivariaten Version meines ersten Papers)
\end{lemma}

\temp{Möglicherweise: erstes Paper multivariat schreiben, dise beiden Resultate daraus zitieren.}*/

\/*For all $k\in\N$, let $\psi_k:\Rd\ra\R$ be some continuous nonnegative function such that $\psi_k\vert_{[-k,k]^d}=1$, $\norm{\psi_k}_\infty=1$ and $\supp(\psi_k)\subset [-k-1,k+1]^d$. Then the following lemmata hold.

\begin{lemma}
\label{lemma:locvague}
    $\mu_n$ converges vaguely to $\mu$ if and only if $\psi_k\mu_n$ converges vaguely to $\psi_k\mu$ for all $k\in\N$.
\end{lemma}
\begin{proof}
    ''$\Ra$'' Let $f\in C_c(\Rd)$ and $k\in\N$. Then 
    \begin{align*}
        \intrd f(x) \psi_k(x)\mu_n(\dd x)&\ra\intrd f(x)\psi_k(x)\mu(\dd x)\ntoinf
    \end{align*}
    
    since $f\cdot\psi_k\in C_c(\Rd)$ and $\mu_n\cv\mu$.\\
    ''$\La$'': Let $f\in C_c(\Rd)$. Then there exists $k\in\N$ such that $\supp(f)\subset[-k,k]^d$ and therefore $f\cdot\psi_k=f$. It follows
    \begin{align*}
        \intrd f(x)\mu_n(\dd x)&=\intrd f(x)\psi_k(x)\mu_n(\dd x)\\
        &\ra \intrd f(x)\psi_k(x)\mu(\dd x)\\
        &=\intrd f(x)\mu(\dd x)
    \end{align*}
    as $n\toinf$, since $\psi_k\mu_n\cv\psi_k\mu$.
\end{proof}*/

\/*
\begin{remark}
    The statement in \Cref{lemma:locunifvague} is not true, if the uniform compact support of the measures is omitted. A counterexample is given for example by the sequence $\mu_n=\delta_n$, which converges vaguely to $0$ as it vanishes as $n\toinf$ on any compact set, but does not converge uniformly $\varphi$-vaguely for any $\varphi\in D$, as for any $n\in\N$ there exists some $f\in C_c^\varphi$ with $\norm{f}_\varphi=1$ and $f(n)=\norm{\varphi}_\infty/2$.
\end{remark}
*/
\/*
We also use:
\begin{lemma}
\label{lemma:unifvaguenorm}
    Assume that $\mu_n(\Rd)=\mu(\Rd)$ for all $n\in\N$. Then $\mu_n\cupv\mu$ if and only if $\mu_n\ra\mu$ in $\norm{\cdot}_\varphi$.
\end{lemma}

\begin{proof}
    By \Cref{eq:duality}, convergence in $\norm{\cdot}_\varphi$ is equivalent to 
    $$\lim_{n\toinf}\sup_{\substack{f\in C^\varphi(\Rd) \\ \norm{f}_\varphi\leq 1}}\abs{\int f\dd(\mu_n-\mu)}=0,$$
    while uniform $\varphi$-vague convergence is equivalent to 
    $$\lim_{n\toinf}\sup_{\substack{f\in C_c^\varphi(\Rd) \\ \norm{f}_\varphi\leq 1}}\abs{\int f\dd(\mu_n-\mu)}=0.$$
    The difference is only that for uniform $\varphi$-vague convergence the supremum is taken only over $\varphi$-continuous functions which also have compact support.
    Now, for any fixed $n\in\N$ and $\varepsilon>0$, there exists some $k>0$ such that $\abs{\mu_n-\mu}(\R^d\setminus[-k,k]^d)\leq\varepsilon$. Let $f\in C^\varphi(\Rd)$ with $\norm{f}_\varphi\leq 1$. As $(\mu_n-\mu)(\Rd)=0$, 
    $$\intrd f\dd (\mu_n-\mu) = \intrd f-f(k\one)\dd (\mu_n-\mu)$$

    ''$\La$'' follows directly from \Cref{eq:duality}.\\
    ''$\Ra$'' 
    Let $f\in C^\varphi$ with $\pnorm{f}\leq 1$. Due to the uniformly bounded support of the measures, there exists $\tilde f\in C_c^\varphi$ with $\pnorm{\tilde f}\leq 1$,  $\supp(\tilde f)\subset[-2k,3k]^d$ and $\tilde f(x)=f(x)-f(-k\one)$ for all $x\in[-k,k]$. As the measures are supported on $[-k,k]$ and $\mu_n(\Rd)=0$ as well as $\mu(\Rd)=0$, we have $\intrd f\dd\mu_n=\intrd \tilde f\dd\mu_n$ and $\intrd f\dd\mu=\intrd \tilde f\dd\mu$. Thus
    $$\sup_{\substack{f\in C^\varphi\\ c_f\leq 1}}\int f\dd(\mu-\mu_n)\leq \sup_{\substack{f\in C_c^\varphi\\ c_f\leq 1}}\int f\dd(\mu-\mu_n).$$
    Hence, if $\mu_n\cupv\mu$, also $\norm{\mu_n-\mu}_\varphi\ra 0$ as $n\toinf$ by \Cref{eq:duality}.

    Let $f\in C^\varphi$ with $c_f\leq 1$. Due to the uniformly bounded support of the measures, there exists $\tilde f$ with $\tilde f(-k)=0$, $\supp(\tilde f)\subset[-k,k+1]$ and $\tilde f(x)=f(x)-f(-k)$ for all $x\in[-k,k]$. As the measures are supported on $[-k,k]$ and $\mu_n(\R)=0$ and $\mu(\R)=0$, $\intr fd\mu_n=\intr \tilde fd\mu_n$ and $\intr fd\mu=\intr \tilde fd\mu$. Since $\tilde f(-k)=0=\tilde f(k+1)$, and $c_{\tilde f}\leq 1$, necessarily $\norm{\tilde f}_\infty\leq \varphi((2k+1)/2)$. Hence the function $g=\tilde{f}/\max\{1,\varphi((2k+1)/2)\}$ satisfies $g\in C^\varphi$, $c_g\leq c_f=1$ and $\norm{g}_\infty\leq\frac{\norm{\tilde f}_\infty}{\varphi((2k+1)/2)}\leq 1$. Since $\intr fd\mu=\varphi((2k+1)/2)\intr gd\mu$, we see that
    $$\sup_{\substack{f\in C^\varphi\\ c_f\leq 1}}\int fd\mu\leq \varphi((2k+1)/2)\sup_{\substack{f\in C^\varphi\\ c_f\leq 1\\ \norm{f}_\infty}}\int fd\mu.$$
    Hence, if $\mu_n\cupv\mu$, also $\norm{\mu_n-\mu}_\varphi\ra 0$ as $n\toinf$ by \Cref{eq:duality}.
    
\end{proof}
*/

We also need a slight variation of the Theorem of Arzelá-Ascoli.

\begin{lemma}
\label{lemma:arzelaLocal}
    Let $\varphi\in D$ and $\folge{f}{n}$ be a sequence in $C^\varphi(X)$, uniformly bounded in $\norm\cdot_\infty$ and $\norm\cdot_\varphi$. Then there exists some subsequence $\subfolge{f}{n}{k}$ and some $f\in C^\varphi(X)$ with $\lim_{k\toinf}f_{n_k}=f$ locally uniformly, $\norm{f}_\infty\leq\limsup_{n\toinf}\norm{f_n}_\infty$ and $\norm{f}_\varphi\leq\limsup_{n\toinf}\norm{f_n}_\varphi$. 
\end{lemma}
\begin{proof}
    As $X$ is separable and (uniformly) locally compact, there exists an increasing countable compact exhaustion, i.e. a sequence of compact sets $K_1\subset \mathring K_2\subset K_2\subset\mathring K_3\ldots\subset X$ where $K_k$ is compact for all $k\in\N$ and $X=\bigcup_{k=1}^\infty K_k$, see \cite[Ch. 1 §9.9 Prop. 15]{bourbaki1966topology}. Considering the restriction  of $\folge{f}{n}$ to $K_i$, the Theorem of Arzelá-Ascoli yields the existence of a subsequence converging uniformly to some $\varphi$-continuous function $f_i:K_i\ra \R$ with $\norm{f_i}_\varphi\leq\limsup_{n\in\N}\norm{f_n}_\varphi$ and $\norm{f_i}_\infty\leq\limsup_{n\in\N}\norm{f_n}_\infty$. A diagonal argument then gives the existence of some subsequence converging to some $f:X\ra\R$ with $\norm{f}_\infty\leq\limsup_{n\in\N}\norm{f_n}_\infty$ and $\norm{f}_\varphi\leq\limsup_{n\in\N}\norm{f_n}_\varphi$, where the convergence is now just locally (i.e. on compact sets) uniform and globally only pointwise.
\end{proof}

\begin{lemma}
\label{lemma:locunifvague}
    If $\mu_n$ converges to $\mu$ weakly, then $\mu_n\cupv\mu$ for all $\varphi\in D$, or equivalently $\mu_n+(\mu(X)-\mu_n(X))\delta_{x_0}$ converges to $\mu$ in $\norm\cdot_\varphi$ for all $\varphi\in D$ for any fixed $x_0\in X$. 
\end{lemma}
\begin{proof}

Without loss of generality let $\mu=0$, otherwise consider the sequence $\mu_n-\mu$. Then $\mu_n(X)\ra 0$ as $n\toinf$, since 
$$\mu_n(X)=\intx 1 \dd\mu_n\ra\intx1\dd\mu=\mu(X).$$ Hence we can assume without loss of generality that $\mu_n(X)=0$ for all $n\in\N$, otherwise we could consider the sequence $\mu_n-\mu_n(X)\delta_{x_0}$ for some $x_0\in X$ since adding a vanishing atom at some fixed point neither affects weak nor uniform $\varphi$-vague convergence.

    Assume that there exists some $\varphi\in D$ such that not $\mu_n\cupv 0$. Then there exists $\varepsilon>0$, a subsequence $\folge{\mu}{n'}$ and a sequence of functions $\folge{f}{n'}$ in $C^\varphi(X)$ with $\pnorm{f_{n'}}\leq1$ and $\norm{f_{n'}}_\infty\leq 1$ for all $n'\in\N$ such that 
    $$\abs{\intx f_{n'}\dd\mu_{n'}}>\varepsilon$$
    for all $n'\in\N$.  
    The sequence $\left(f_{n'}\right)_{n'\in\N}$ is then uniformly bounded and uniformly equicontinuous as $\abs{f_{n'}(x)-f_{n'}(y)}\leq\varphi(\rho(x,y))$ for all $x,y\in X$. By \Cref{lemma:arzelaLocal}, there exists a further subsequence $\folge{f}{n''}$ and some function $f\coloneqq \lim_{n''\toinf}f_{n''}\in C^\varphi(X)$, where the convergence is locally uniform, such that $\norm f_\varphi\leq 1$ and $\norm{f}_\infty\leq 1$. Let $K\subset X$ be compact. Then
    $$\abs{\intx (f-f_{n''})\dd\mu_{n''}}\leq\norm{(f-f_{n''})\vert_K}_\infty\norm{\mu_{n''}}_{var}+\norm{f-f_{n''}}_\infty\abs{\mu_{n''}}(K^c).$$
    By \Cref{lemma:vaguebounded}, $\norm{\mu_{n''}}_{var}$ is bounded, while due to the locally uniform convergence $f_{n''}\ra f$, the term $\norm{(f-f_{n''})_K}_\infty$ converges to zero for any fixed $K$. $\norm{f-f_{n''}}_\infty$ is uniformly bounded, while $\abs{\mu_{n''}}(K^c)$ becomes arbitrarily small for the right choice of $K$ by the uniform tightness of $\folge{\mu}{n}$ given by Prokhorov's theorem. Hence, for $n''$ big enough 
    $$\abs{\intx (f-f_{n''})\dd\mu_{n''}}\leq \frac{\varepsilon}{2}.$$
    But then
    \begin{align*}
        \abs{\intx f\dd\mu_{n''}}\geq\abs{\intx f_{n''}\dd\mu_{n''}}-\abs{\intx (f-f_{n''})\dd\mu_{n''}}\geq\frac{\varepsilon}{2}
    \end{align*}
    for $n''$ big enough. This contradicts the weak convergence of $\mu_n$ to $0$, as $f\in C_b(X)$.
    That this also implies convergence in $\norm\cdot_\varphi$ of $\mu_n+(\mu(X)-\mu_n(X))\delta_0$ to $\mu$ follows from \Cref{rem:wasserstein_unifvague_convergence}. 
\end{proof}

\section{Decomposition results}

We get to one of the main results, which states that a sequence is vaguely converging if and only if for all $\varphi\in D$ it can be decomposed as the sum of a sequence converging in $\norm{\cdot}_\varphi$ and a sequence vanishing asymptotically on compact sets.

\begin{theorem}
\label{theo:main}
 $\mu_n$ converges to $\mu$ vaguely if and only if for all $\varphi\in D$ there exist two sequences of finite signed measures $\left(\mu^1_n\right)_{n\in\N}$ and $\left(\mu^2_n\right)_{n\in\N}$ depending on $\varphi$ such that $\mu_n=\mu^1_n+\mu^2_n$, that $\mu^1_n(X)=\mu(X)$ for all $n\in\N$ and $\mu^1_n\ra\mu$ in $\norm{\cdot}_\varphi$, and that $\abs{\mu^2_n}(K)\ra 0$ for all compact sets $K$ as $n\toinf$. 
\end{theorem}
\begin{proof}
    ''$\La$'': Let $f\in C_c(X)$. Since $f$ is continuous and has compact support, it is uniformly continuous, hence there exists $\varphi\in D$ such that $f\in C_c^\varphi(X)$, see \Cref{rem:vag1}. Let $\mu^1_n$ and $\mu^2_n$ be as given in the statement for this $\varphi$. Then 
    \begin{equation}
    \label{eq:mainProofLeft}
    \abs{\intx fd\mu_n-\intx fd\mu}\leq\abs{\intx fd\mu^1_n-\intx fd\mu}+\abs{\intx fd\mu^2_n}.
    \end{equation}
    Since $\abs{\mu_n^2}(\supp(f))\ra 0$ as $n\toinf$ and $f$ is bounded, the second summand converges to zero as $n\toinf$. From \Cref{eq:duality} we get $\abs{\intx fd\mu^1_n-\intx fd\mu}\leq\pnorm{f}\norm{\mu^1_n-\mu}_\varphi$, where the right side converges to zero as $n\toinf$ since $\mu^1_n$ converges to $\mu$ in $\norm{\cdot}_\varphi$. Hence $\intx fd\mu_n\ra\intx fd\mu$. As $f\in C_c(X)$ was arbitrary, this means $\mu_n\cv\mu$.\\
    
    ''$\Ra$'': Without loss of generality, assume $\mu=0$, otherwise consider $\mu_n-\mu$.
    
    Let $\folge{\mu}{n}$ be vaguely convergent to $0$ and $\varphi\in D$. Let $x_0\in X$ be arbitrary. 
    
    As $X$ is separable and (uniformly) locally compact, there exists an increasing countable compact exhaustion, i.e. a sequence of compact sets $K_1\subset \mathring K_2\subset K_2\subset\mathring K_3\ldots\subset X$ where $K_k$ is compact for all $k\in\N$ and $X=\bigcup_{k=1}^\infty K_k$, see \cite[Ch. 1 §9.9 Prop. 15]{bourbaki1966topology}.
    
    
    Moreover, using Urysohn's lemma,  for each $k\in\N$ there exists some function $\psi_k\in C_c(X)$ such that $\psi_k\equiv 1$ on $K_k$ and $\psi_k(x)\in[0,1]$ for all $x\in X$. Then $\psi_k\mu_n$ converges weakly to $\psi_k\mu=0$ as $n\toinf$ for all $k\in\N$, since $f\cdot \psi_k\in C_c(X)$ for all $f\in C_b(X)$ and hence $\intx f\psi_k\dd\mu_n\ra\intx f\psi_k\dd\mu$ as $n\toinf$. 
    We define 
    $$\tilde\mu_n^k\coloneqq\psi_k\mu_n-(\psi_k\mu_n)(X)\delta_{x_0},$$
    so that $\tilde\mu^k_n$ converges weakly and,  by \Cref{lemma:locunifvague}, in $\norm{\cdot}_\varphi$ to $0$ as $n\toinf$. Then for all $k\in\N$ there exists $M_k\in\N$ such that 
    $$\norm{\tilde\mu_n^{k}}_\varphi\leq 1/k$$
    and 
    $$\abs{(\psi_k\mu_n)(X)}\leq 1/k$$
    for all $n\geq M_k$. Without loss of generality, the sequence $\folge{M}{k}$ can be chosen to be strictly increasing. Now, define the sequence $\left(\mu^1_n\right)_{n\in\N}$ as $$\tilde\mu_1^1,\tilde\mu_2^1,\ldots,\tilde\mu_{M_2-1}^{1},\tilde\mu_{M_2}^{2},\tilde\mu_{M_2+1}^{2},\ldots,\tilde\mu_{M_3-1}^{2},\tilde\mu_{M_3}^{3},\tilde\mu_{M_3+1}^{3},\ldots,\tilde\mu_{M_4-1}^{3},\tilde\mu_{M_4}^{4},\tilde\mu_{M_4+1}^{4},\ldots$$
    i.e. $\mu^1_n=\tilde\mu_n^1$ for $n<M_2$ and $\mu_n^1=\tilde\mu_n^{k}$ for $n\in \{M_k,\ldots,M_{k+1}-1\}$ with $k\geq 2$. Then by definition $\mu_n^1(X)=0$ for all $n\in\N$. Moreover, for all $k\geq 2$ and $n\in M_k,\ldots,M_{k+1}-1$, 
    \begin{align*}
        \norm{\mu^1_n}_\varphi&=\norm{\tilde\mu_n^{k}}_\varphi\leq 1/k.
    \end{align*} 
    Hence $\left(\mu^1_n\right)_{n\in\N}$ converges to $0$ in $\norm{\cdot}_\varphi$ as $n\toinf$. Let $\mu^2_n=\mu_n-\mu^1_n$ for all $n\in\N$. Then trivially $\mu_n=\mu^1_n+\mu^2_n$.  
    
    If now $K\subset X$ is an arbitrary compact set, then the sequence of interiors of the $K_k$ forms an open cover of $K$. The existence of a finite subcover with the increasingness of the exhaustion then implies that there exists some $k\in\N$ such that $K\subset K_k$. 
    But then for all $n\in\{M_{\tilde k},\ldots,M_{\tilde k+1}-1\}$ with $\tilde k\geq \min(k,2)$
    \begin{align*}
    \abs{\mu_n^2}(K)&=\abs{\mu_n-\psi_{ {\tilde k}}\mu_n+(\psi_{{\tilde k}}\mu_n)(X)\delta_{x_0}}(K)\\
    &\leq\abs{\psi_{{\tilde k}}\mu_n(X)}\\
    &\leq 1/{\tilde k}
    \end{align*}
    since $\psi_{{\tilde k}}\equiv1$ on $K_{\tilde k}\supset K_k$. Hence $\abs{\mu_n^2}(K)$ converges to $0$ for $n\toinf$.
\end{proof}

We chose the index for creating the diagonal sequence $\mu_n^1$ out of the sequences $\mu_n^k$ depending on $\varphi$, which lead to the decomposition of the vaguely converging sequence being dependent from $\varphi$. In general, this dependence is necessary, i.e. the sequences $\mu_n^1$ and $\mu_n^2$ in \Cref{theo:main} cannot in general be chosen independently from $\varphi$,
as the following example shows. 
\begin{example}
\label{example:notindependentchoosable}
    Let $X=\R$ with the Euclidean metric. For all $n\in\N$, let 
    $$\mu_n=\sum_{i=1}^n(\delta_i-\delta_{i+\frac{1}{n}}).$$
    Then $\mu_n$ converges vaguely to $0$ as $n\toinf$. However, let $\mu^1_n,\mu^2_n$ be such that $\mu_n=\mu^1_n+\mu^2_n$ and $\mu^1_n(\R)=0$ for all $n\in\N$, and $\abs{\mu^2_n}(K)\ra 0$ as $n\toinf$ for all compact $K\subset\R$. We show that then there exists a $\varphi\in D$ such that $\mu^1_n$ does not converge to $0$ in $\norm{\cdot}_\varphi$.
    
    Let $k\in\N$ and $\varepsilon>0$. Then there exists $N_k>k$ such that $\abs{\mu^2_n}([0,k+1])\leq\varepsilon$ for all $n\geq N_k$. Inductively, we can define these $N_k$ strictly increasing in $k$.
    Define $\tilde\varphi:[0,\infty)\ra\R$ by $\tilde\varphi(0)=0$, $\tilde\varphi(1/N_k)=k^{-1/2}$, $\tilde\varphi(x)=\tilde\varphi(1/N_1)$ for $x>1/N_1$ and $\tilde\varphi$ being affine on $[1/{N_{k+1}},1/N_k]$ for all $k\in\N$. Then $\tilde\varphi$ is monotonically increasing, uniformly continuous, bounded and $\tilde\varphi(0)=0$. Since each uniformly continuous, bounded function on $[0,\infty)$ allows a concave and bounded modulus of continuity, see \cite[Ch. 2, Lemma 6.1]{devore1993constructive}, there exists some $\varphi\in D$ and $c>0$ with $\varphi\geq c\tilde\varphi$.
    
    For all $k\in\N$ define the function $f_{N_k}$ by
    $$f_{N_k}(x)=\begin{cases}
        \varphi(1/2)-\varphi(\abs{x-j}),&x\in [j-1/2,j+1/2)\text{ for some }j\in \{1,\ldots, k\}\\
        0,&\text{otherwise,}
    \end{cases}$$
see \Cref{fig:placeholder}.
    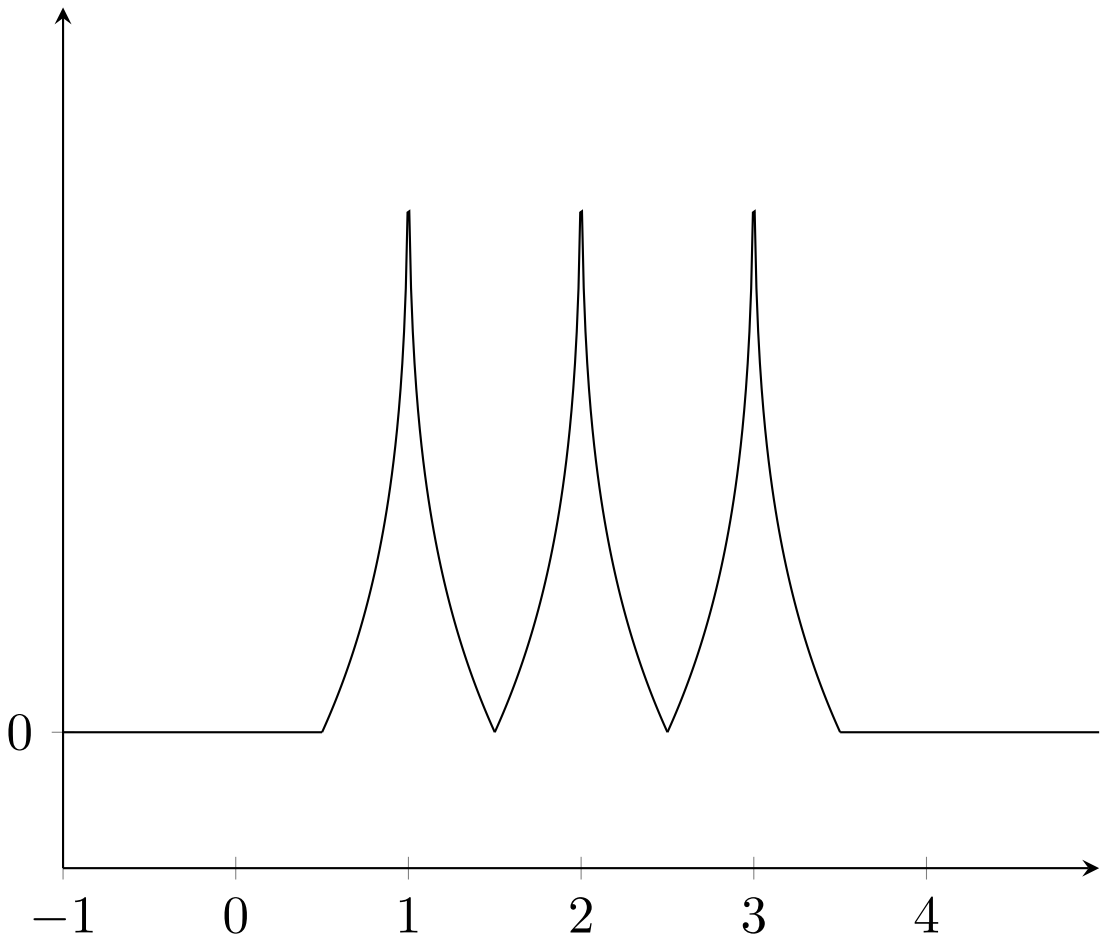
\begin{figure}[h]
        \centering
        \begin{tikzpicture} 
        \begin{axis}[
            axis lines = left,
            ymin = -0.15,
            ymax = 0.8,
            xmin = -1, 
            xmax = 5,
            xtick = {-1,0,1,2,3,4},
            ytick = {0}
            ] 
        \addplot[ 
            domain = -1 : 0.5, 
            samples = 100, 
            ] {0}; 
        \addplot[
            domain = 0.5 : 1.5,
            samples = 100,
        ] {sqrt(sqrt(1/2))-sqrt(sqrt(abs(x-1)))};
                \addplot[
            domain = 1.5 : 2.5,
            samples = 100,
        ] {sqrt(sqrt(1/2))-sqrt(sqrt(abs(x-2)))};
                \addplot[
            domain = 2.5 : 3.5,
            samples = 100,
        ] {sqrt(sqrt(1/2))-sqrt(sqrt(abs(x-3)))};
        \addplot[ 
            domain=3.5 : 5, 
            samples=100, 
            ] {0}; 
    \end{axis} 
    \end{tikzpicture} 
        \caption{$f_{N_3}$ with $\varphi(x)=\min(1,\sqrt[4]x)$}
        \label{fig:placeholder}
    \end{figure}

    Then $f_{N_k}\in C_c^\varphi(\R)$, $\norm{f_{N_k}}_\varphi=1$, $\norm{f_{N_k}}_\infty=\varphi(1/2)\leq 1$ and $\supp(f_{N_k})\subset [0,k+1]$, hence
    \begin{align*}
        \intr f_{N_k}d\mu^1_{N_k}&=\intr f_{N_k}d\mu_{N_k}-\intr f_{N_k} d\mu^2_{N_k}\\
        &\geq\intr f_{N_k}d\mu_{N_k}-\norm{f_{N_k}}_\infty\abs{\mu_{N_k}^2}([0,k+1])\\
        &\geq \left(\sum_{j=1}^{k}\left( f_{N_k}(j)-f_{N_k}(j+1/N_k)\right)\right) - \varepsilon\\
        &=k\varphi(1/N_k)-\varepsilon\\
        &\geq ck^{1/2}-\varepsilon
    \end{align*}
    which converges to infinity as $k\toinf$. Since the functions $f_{N_k}$ are all in $C_c^\varphi(\R)$ with $\norm{f_{N_k}}_\varphi=1$ and $\norm{f_{N_k}}_\infty\leq 1$, it follows from \Cref{eq:duality} that $\mu^1_n$ does not converge in $\norm{\cdot}_\varphi$ to $0$.
\end{example}

Sometimes, vague convergence is also defined by \Cref{eq:intconv} holding for all $f\in C_0(X)$. This definition for vague convergence is equivalent to our definition of vague convergence plus uniform boundedness in variation, see \Cref{lemma:vaguebounded}. 
A similar statement to \Cref{theo:main} holds also for this notion of vague convergence.

\begin{corollary}
\label{cor:main_third_vague_conv}
$\lim_{n\toinf}\intx f\dd\mu_n=\intx f\dd\mu$ for all $f\in C_0(X)=\overline{C_c(X)}$ if and only if for all $\varphi\in D$ there exist two sequences of signed measures $\left(\mu^1_n\right)_{n\in\N}$ and $\left(\mu^2_n\right)_{n\in\N}$ depending on $\varphi$ which are uniformly bounded in variation such that $\mu_n=\mu^1_n+\mu^2_n$, that $\mu^1_n(X)=\mu(X)$ for all $n\in\N$, and that $\mu^1_n\ra\mu$ in $\norm{\cdot}_\varphi$ and $\abs{\mu^2_n}(K)\ra 0$ as $n\toinf$ for all compact $K\subset X$. 
\end{corollary}
\begin{proof}
    Follows directly from  \Cref{theo:main} with its proof and \Cref{lemma:vaguebounded}. Note that the sequences constructed in the proof of \Cref{theo:main} were constructed in such a way that uniform boundedness in variation of $\folge{\mu}{n}$ implies uniform boundedness in variation of $\left(\mu_n^1\right)_{n\in\N}$ and $\left(\mu_n^2\right)_{n\in\N}$.
\end{proof}

\begin{remark}
    One could also consider the set of unformly continuous functions such that $\lim_{\rho(x,x_0)\toinf}f(x)=0$ for any and hence all $x_0\in X$. This would be the closure with respect to the supremum norm of the set of all uniformly continuous functions with bounded support. An analogous statement to \Cref{cor:main_third_vague_conv} holds also in this case, with the difference that then $\abs{\mu_n^2}(K)\ra 0$ as $n\toinf$ not only for all compact $K\subset X$, but for all bounded and closed $K\subset X$.
\end{remark}

\/*
Let 
$$\tilde{C_0}(X)\coloneqq\{f\in C_b(X):\lim_{\rho(x,x_0)\ra\infty}f(x)=0\text{ for any and hence all } x_0\in X\}.$$
Say that a sequence converges $\tilde C_0(X)$-vaguely, if \Cref{eq:intconv} holds for all $f\in \tilde C_0(X)$.
Generally $C_0(X)\subset \tilde C_0(X)\subset C_b(X)$. When $X$ is proper, $C_0(X)=\tilde{C_0}(X)$. If $X$ is bounded, then $\tilde{C}_0(X)=C_b(X)$. In $X=(0,\infty)$ with the euclidean metric, $C_0(X)\subsetneq\tilde{C}_0(X)\subsetneq C_b(X)$, as $x\mapsto 1\in C_b(X)\setminus \tilde C_0(X)$ and $x\mapsto\max(0,1-x)\in\tilde C_0(X)\setminus C_0(X)$. One can also see $\tilde C_0(X)$ as the closure with respect to the supremum norm of the set of all uniformly continuous functions with bounded support. A similar statement to \Cref{theo:main} then holds.
\begin{corollary}
\label{cor:main_other_vague_conv}
Let $x_0\in X$. Then $\lim_{n\toinf}\intx f\dd\mu_n=\intx f\dd\mu$ for all bounded uniformly continuous functions $f$ with $\lim_{\rho(x,x_0)\ra\infty}f(x)=0$ if and only if for all $\varphi\in D$ there exist two sequences of signed measures $\left(\mu^1_n\right)_{n\in\N}$ and $\left(\mu^2_n\right)_{n\in\N}$ depending on $\varphi$ which are uniformly bounded in variation such that $\mu_n=\mu^1_n+\mu^2_n$, that $\mu^1_n(X)=\mu(X)$ for all $n\in\N$, and that $\mu^1_n\ra\mu$ in $\norm{\cdot}_\varphi$ and $\abs{\mu^2_n}(K)\ra 0$ as $n\toinf$ for all bounded and closed $K\subset X$. 
\end{corollary}
\begin{proof}
    We orient ourselves on the proof of \Cref{theo:main} and note the differences here. Let $x_0\in X$ be arbitrary, but fixed.
    
    ''$\La$'' Has little changes. To see that in \Cref{eq:mainProofLeft}, $\abs{\intx fd\mu_n^2}$ still converges to zero as $n\toinf$, let $\folge{r}{m}$ be a sequence in $(0,\infty)$ such that $\abs{f(x)}  \leq \frac{1}{m}$ if $\rho(x,x_0)\geq r_m$. We write
    \begin{align*}
    \abs{\intx fd\mu_n^2}&\leq \int_{X\setminus \overline B_{r_m}}\abs{f}d\abs{\mu_n^2}+\int_{\overline B_{r_m}}\abs{f}d\abs{\mu_n^2}\\
    &\leq\frac{1}{m}\left(\sup_{n\in\N}\abs{\mu_n^2}(X\setminus \overline B_{r_m})\right)+\norm{f}_\infty \abs{\mu_n^2}(\overline B_{r_m}),
    \end{align*}
    and since $\lim_{n\toinf}\abs{\mu_n^2}(\overline B_{r_m})=0$ for all $m\in\N$, we get 
    $$\lim_{n\toinf}\intx fd\mu_n^2=0$$
    by a diagonal argument. The rest of the proof of ''$\La$'' carries over.

    In ''$\Ra$'', we use an exhaustion with closed bounded sets instead, i.e. define $K_k=\overline{B}_{k}(x_0)$ for all $k\in\N$ and let $\psi_k:X\ra[0,1]$ be uniformly continuous, vanishing at infinity and such that $\psi_k=1$ on $K_k$, e.g.
    $$\psi_k(x)=\frac{1}{1+\rho(x,K_k)}.$$ We then use the same construction with very similar arguments to get the sequences $\left(\mu_n^1\right)_{n\in\N},\left(\mu_n^2\right)_{n\in\N}$ such that $\mu_n^1$ converges in $\norm{\cdot}_\varphi$ to $\mu$ and $\mu_n^2$ vanishes on closed bounded sets. Since $\mu_n^1$ and $\mu_n^2$ each have a $[0,1]$-valued density with relation to $\mu_n$, up to an atom at $x_0$ whose mass vanishes as $n\toinf$, the sequences $\left(\mu_n^1\right)_{n\in\N}$ and $\left(\mu_n^2\right)_{n\in\N}$ are uniformly bounded in variation as $\folge{\mu}{n}$ is so by \Cref{lemma:vaguebounded}.
\end{proof}

\begin{remark}
    \label{rem:mainTheoNoLocalCompactness}
    Sometimes, $C_0(X)$ is also defined as the set of functions vanishing at infinity in the sense that $\lim_{\rho(x,x_0)\toinf}f(x)=0$ for any and hence all $x_0\in X$. 
\end{remark}
*/

We can now easily see that a sequence of nonnegative finite measures is vaguely converging if and only if it is the sum of a weakly converging sequence and a sequence vanishing on compact sets. The same statement is however not true for signed measures.

\begin{corollary}
\label{cor:vaguesumpos}
    Let $\mu_n,\mu$ be nonnegative and finite. Then $\mu_n$ converges to $\mu$ vaguely if and only if there exist sequences $\mu_n^1$ and $\mu_n^2$ such that $\mu_n=\mu_n^1+\mu_n^2$ for all $n\in\N$, $\mu_n^1$ converges to $\mu$ weakly and $\abs{\mu_n^2}(K)\ra0$ as $n\toinf$ for any compact set $K$.
\end{corollary}
\begin{proof}
    The sufficiency for vague convergence of such a decomposition is clear. 
    Conversely, assume $\mu_n$ converges to $\mu$ vaguely and let $x_0\in X$. Then there exists a decomposition as in \Cref{theo:main} for some $\varphi\in D$. By the construction given in the proof of \Cref{theo:main}, $\mu_n^1$ can be chosen to be of the form 
    
    $$\mu_n^1=\psi_{k_n}\mu_n+(1-\psi_{k_n})\mu +z_n\delta_{x_0}$$ 
    for all $n\in\N$ and some $z_n\in\R$ and $k_n\in\N$, with $\psi_k(x)\in[0,1]$ for all $x\in X$. Then $\mu_n^1$ is nonnegative as well, except for possibly having a negative atom at $x_0$, which does however vanish as $n\toinf$, as seen in the proof of \Cref{theo:main}. Hence if we set $\tilde\mu_n^1=\mu_n^1+z\delta_{x_0}$ and $\tilde\mu=\mu+z\delta_{x_0}$ for some $z$ large enough, now not depending on $n$, then $\tilde\mu_n^1$ and $\tilde\mu$ are nonnegative measures. However, $\tilde\mu_n^1$ does still converge in $\norm{\cdot}_\varphi$ to $\tilde\mu$ 
    by \eqref{eq:duality}. By choosing $z>0$ we can also make sure that $\mu(X)\neq 0$ and $\inf_{n\in\N}\mu_n(X)>0$.

    Now $\tilde\mu_n^1/\tilde\mu(X)$ and $\tilde\mu/\tilde\mu(X)$ are probability measures. By \cite[Thm. 6.8]{villani2008optimal}, convergence in $\norm{\cdot}_\varphi$ metrizes weak convergence for probability measures, since the metric $\rho_\varphi(x,y)=\varphi(\abs{x-y})$ on $X$ is bounded. Hence $\tilde\mu_n^1/\tilde\mu(X)$ converges weakly to $\tilde\mu/\tilde\mu(X)$. But since neither multiplication of the whole sequence with a nonzero scalar nor adding the same atom to the whole sequence influences weak convergence, it follows that then actually also $\mu_n^1$ converges to $\mu$ weakly.
\end{proof}

\begin{corollary}
    \Cref{cor:vaguesumpos} does not hold in general for signed measures.
\end{corollary}
\begin{proof}
    Let $\mu_n$ converge to $\mu$ vaguely and assume that there exists a decomposition $\mu_n=\mu_n^1+\mu_n^2$, where $\mu_n^1$ converges to $\mu$ weakly and $\mu_n^2$ vanishes on compact sets. We can assume without loss of generality that $\mu_n^1(X)=\mu(X)$ for all $n\in\N$, otherwise we add an atom of mass $\mu(X)-\mu_n^1(X)$ at some fixed $x_0\in X$ to $\mu_n^1$ and subtract it from $\mu_n^2$. Due to the weak convergence, these atoms would vanish as $n\toinf$, hence $\mu_n^2$ would still vanish on compact sets and $\mu_n^1$ would still converge weakly to $\mu$. Then by \Cref{lemma:locunifvague}, $\mu_n^1$ converges to $\mu$ in $\norm{\cdot}_\varphi$ for all $\varphi\in D$. Hence we found a decomposition as in \Cref{theo:main}, but independent from $\varphi$. \Cref{example:notindependentchoosable} however shows that this is in general not possible.
\end{proof}

In \Cref{theo:main}, it is not enough to consider only $\varphi$ from some countable subset of $D$. More generally, there needn't exist an at most countable family of metrics which can replace the norms $\norm{\cdot}_\varphi$ in \Cref{theo:main}.
\begin{theorem} Let $X$ be not everywhere discrete, i.e. assume that there exists some $x_0\in X$ and $\folge{x}{n}$ in $X$ with $\lim_{n\toinf}x_n=x_0$ and $x_0\neq x_n$ for all $n\in\N$.
Let $M$ be the set of finite signed measures on $X$. Then there does not exist an at most countable family of metrics $\folge[I]{d}{i}$ on $M$ such that the following statement holds: a sequence $\folge{\mu}{n}$ in $M$ converges to some $\mu\in M$ vaguely if for each metric $d_i$ there exist sequences $\mu_n^1, \mu_n^2$ in $M$ such that $\mu_n=\mu_n^1+\mu_n^2$ for all $n\in\N$, where $\mu_n^2$ vanishes on compact sets as $n\toinf$ and $\mu_n^1$ converges to $\mu$ in $d_i$ as $n\toinf$.
\end{theorem}
\begin{proof}
    Let $\folge[I]{d}{i}$ be some at most countable set of metrics on $M$. Without loss of generality, $I=\N$. Assume the statement would hold for this family of metrics. Let $x_0,x_n\in X$ such that $\lim_{n\toinf}x_n=x_0$ and $x_n\neq x_0$ for all $n\in\N$.
    
    For each $k\in\N$, the sequence $k(\delta_{x_0}-\delta_{x_n})$ converges weakly and hence also vaguely to $0$ as $n\toinf$. Hence for all $i,k,n\in\N$ there exists a signed measure $\leftindex_i\mu^k_n$ (corresponding to $\mu_n^1$ in the decomposition of the sequence $\mu_n=k(\delta_{x_0}-\delta_{x_n})$ with relation to the metric $d_i$) such that 
    $$d_i(\leftindex_i\mu^k_n,0)\ra 0$$
    as $n\toinf$ for all $i,k\in\N$ and 
    $$\abs{\leftindex_i\mu^k_n-k(\delta_{x_0}-\delta_{x_n})}(K)\ra 0$$ as $n\toinf$ for each compact set $K\subset X$ and each $i,k\in\N$. Since $X$ is separable and (uniformly) locally compact, there exists an increasing countable compact exhaustion, i.e. a sequence of compact sets $K_1\subset \mathring K_2\subset K_2\subset\mathring K_3\ldots\subset X$ where $K_k$ is compact for all $k\in\N$ and $X=\bigcup_{k=1}^\infty K_k$, see \cite[Ch. 1 §9.9 Prop. 15]{bourbaki1966topology}. Then for all $m\in\N$ there exists some $N_m$ such that 
    $$\max_{i\in\{1,\ldots,m\}}d_i(\leftindex_i\mu_n^m,0)<1/m$$
    and 
    $$\max_{i\in\{1,\ldots,m\}}\abs{\leftindex_i\mu^m_n-m(\delta_{x_0}-\delta_{x_n})}(K_m)<1/m$$
    for all $n\geq N_m$. Without loss of generality, we can assume $N_{m+1}>N_m$ for all $m\in\N$. Define 
    $$\mu_n\coloneqq n(\delta_{x_0}-\delta_{x_{N_n}}).$$ Then $\mu_n$ is not vaguely converging, since it is not locally uniformly bounded in variation (which is by \Cref{lemma:vaguebounded} a necessary condition for vague convergence), as $\abs{\mu_n}(K)=2n$ for any compact set $K$ containing a neighbourhood of $x_0$ and $n$ big enough. For all compact $K\subset X$ there exists some $n\in\N$ such that $K\subset K_n$, since the interiors of the $K_n$ form an open cover of $K$. Then for all $i\in\N$ and all $n\in\N$ big enough
    $$\abs{\leftindex_i\mu^n_{N_n}-\mu_n}(K)\leq\abs{\leftindex_i\mu^n_{N_n}-\mu_n}(K_n)<1/n,$$
    while
    $$d_i(\leftindex_i\mu_{N_n}^n,0)<1/n,$$
    hence for each of the metrics $d_i$ a decomposition as in the statement is given by $\mu_n^1=\leftindex_i\mu^n_{N_n}$ and $\mu_n^2=\mu_n-\mu_n^1$, even though $\mu_n$ does not converge vaguely.
\end{proof}

\section{Weak convergence of signed measures and Wasserstein metrics}
In this chapter, we study how weak convergence of signed measures is connected to convergence in Wasserstein metrics. If we choose any fixed $\varphi\in D$, then weak convergence of probability measures is metrized by $\norm{\cdot}_\varphi$, see \cite[Thm. 6.9]{villani2008optimal}, since the induced metric $\rho_\varphi$ is bounded. For signed measures, the situation is slightly different: Convergence in $\norm{\cdot}_\varphi$ for \emph{some} $\varphi\in D$ is in general not sufficient for weak convergence of a sequence of finite signed measures, as noted in \cite[Rem. 26]{piccoli2014generalized}. A simple counterexample in $\R$ is given by $\mu_n=n^{1/2}(\delta_{1/n}-\delta_0)$, which converges to zero in $\norm\cdot_\varphi$ and hence uniformly $\varphi$-vaguely for $\varphi(x)=\min(1,x)$, but $\intr \min(1,\abs{x}^{1/3})\dd\mu_n=n^{1/6}$ does not converge to $0$ as $n\toinf$. However, a sequence of finite signed measures converges weakly if and only if it converges $\varphi-$vaguely \emph{for all} $\varphi\in D$ and is uniformly tight.

\begin{lemma}
    \label{cor:main_weak2}
    $\folge{\mu}{n}$ converges weakly to $\mu$ if and only if, for all $\varphi\in D$, $\mu_n$ converges uniformly $\varphi-$vaguely (or equivalently $\mu_n-(\mu_n-\mu)(X)\delta_{x_0}$ converges in $\norm{\cdot}_\varphi$ for arbitrary fixed $x_0\in X$) to $\mu$ and $\folge\mu n$ is uniformly tight.
\end{lemma}
\begin{proof}
    Assume that $\mu_n$ converges weakly to $\mu$. Then the sequence is uniformly tight by Prokhorov's theorem, see e.g. \cite[Prop. 2.4]{herdegen2022vague}. Uniform $\varphi$-vague convergence for all $\varphi\in D$  is given by \Cref{lemma:locunifvague}.

    Conversely, assume that the sequence is uniformly tight and converges uniformly $\varphi$-vaguely for all $\varphi\in D$. Let $f$ be continuous and bounded and $\varepsilon>0$ be arbitrary. Then there exists some compact set $K$ such that $\mu(K^c)<\frac{\varepsilon}{4\norm{f}_\infty}$ and $\mu_n(K^c)<\frac{\varepsilon}{4\norm{f}_\infty}$ for all $n\in\N$. As $K$ is compact, $f$ is uniformly continuous on $K$, hence by McShane's lemma, there exists some $\varphi\in D$ and $\tilde g\in C^\varphi(X)$ such that $\tilde g=f$ on $K$, since the Lipschitz-continuous functions in $(X,\varphi\circ\rho)$ are exactly the $\varphi$-continuous functions in $(X,\rho)$. By setting 
    $$g(x)=\begin{cases}
        \tilde g(x)&, \abs{\tilde g(x)}\leq\norm{f}_\infty\\
        \norm{f}_\infty&, \tilde g(x)>\norm{f}_\infty\\
        -\norm{f}_\infty&, \tilde g(x)<-\norm{f}_\infty
    \end{cases}$$
    we get $g\in C^\varphi(X)$ with $g=f$ on $K$, with $\norm{g}_\varphi\leq\norm{f}_\varphi$ and $\norm{g}_\infty\leq\norm{f}_\infty$.
    Then 
    \begin{align*}
        \abs{\intx f\dd(\mu_n-\mu)}&=\abs{\intx g\dd(\mu_n-\mu)+\int_{K^c}(f-g)\dd(\mu_n-\mu)}\\
        &\leq \abs{\intx g\dd(\mu_n-\mu)}+2\norm{f}_\infty\left(\abs{\mu_n}(K^c)+\abs{\mu}(K^c)\right)\\
        &\leq\abs{\intx g\dd(\mu_n-\mu)}+\varepsilon.
    \end{align*}
    Since $\intx g\dd(\mu_n-\mu)\ra 0$ as $n\toinf$ by the uniform $\varphi$-vague convergence of $\mu_n$ to $\mu$ and \Cref{rem:vag2}, it follows that $\mu_n$ converges to $\mu$ weakly.
\end{proof}

Compared to the well known statement that weak convergence is equivalent to vague convergence plus uniform tightness, see for example \cite[Prop. 2.4]{herdegen2022vague}, this characterization has the advantage that uniform $\varphi$-vague convergence is metrizable by a norm, in contrast to vague convergence, see \Cref{rem:vaguenotmetrizable} below.
Uniform tightness neither implies nor is a consequence of convergence in all $\varphi$-norms. Examples which fulfil one condition but not the other are given by $\mu_n=\delta_{(-1)^n}$ and $\delta_{n}-\delta_{n+\frac{1}{n}}$ in $X=\R$ with the Euclidean metric. Hence, the condition of uniform tightness in \Cref{cor:main_weak2} cannot be dropped. It is however possible to refine the Wasserstein norms using certain functions with compact sublevels as weights to characterize weak convergence using only convergence in those norms. For this, we need to refine \cite[Thm. 5.1.5]{ambrosio2005gradient} (or alternatively \cite[Example 8.6.5]{bogachev2007measure}). Our refinement is that we assume that $X$ is locally compact, treat arbitrary signed measures instead of just probability measures and that the function $V$ can then be chosen such that it does not take the value $+\infty$ and is continuous.

\begin{lemma}
\label{lemma:tightnessfunction}
    $\folge{\mu}{n}$ is uniformly tight if and only if there exists a continuous function $V:X\ra[0,\infty)$ such that the sets $\{V\leq \alpha\}$ are compact for all $\alpha>0$ and 
    $$\sup_{n\in\N}\intx V\dd\abs{\mu_n}<\infty.$$
    We will call such a function a  \emph{tightness function to $\folge{\mu}{n}$}.
\end{lemma}
\begin{proof}
    The sufficiency of the existence of such a function follows from Markov's inequality, similar as in \cite[Thm. 5.1.5]{ambrosio2005gradient}. 
    
    Assume that $\folge{\mu}{n}$ is uniformly tight. As $X$ is separable and (uniformly) locally compact, there exists an increasing countable compact exhaustion, i.e. a sequence of compact sets $K_1\subset \mathring K_2\subset K_2\subset\mathring K_3\ldots\subset X$ where $K_k$ is compact for all $k\in\N$ and $X=\bigcup_{k=1}^\infty K_k$, see \cite[Ch. 1 §9.9 Prop. 15]{bourbaki1966topology}. Then for all $k\in\N$ there exists some compact set $K\subset X$ such that $\abs{\mu_n}(K^c)\leq 1/k^3$ for all $n\in\N$. Since $K\subset X=\bigcup_{n\in\N}\mathring K_n$, and $K$ is compact, $K$ is covered by finitely many of the $K_n$, hence as the $K_n$ are increasing there exists some $n\in\N$ with $K\subset K_n$. Therefore, there exists some subsequence $\subfolge{K}{n}{k}$ such that $\abs{\mu_n}(K_{n_k}^c)\leq 1/k^3$ for all $n\in\N$. We now define
    $$V(x)=\begin{cases}
        0&, x\in K_{n_1}\\
        k-2+\frac{\rho(x,K_{n_{k-1}})}{\rho(x,K_{n_{k-1}})+\rho(x,K_{n_{k}}^c)}&, x\in K_{n_k}\setminus K_{n_{k-1}}\text{ with }k\in\N_{\geq 2}.
    \end{cases} $$ 
    Then $V$ is continuous and the sublevels $\{V\leq \alpha\}$ are compact for all $\alpha>0$, since they are closed subsets of the compact sets $K_{n_{k+1}}=\{V\leq k\}$ for $\alpha<k\in\N$. As $V(x)=0$ if $x\in K_{n_1}$, 
    $$\intx V\dd\abs{\mu_n}\leq\sum_{k\in\N_{\geq 2}}\int_{K_{n_k}\setminus K_{n_{k-1}}}V\dd\abs{\mu_n}\leq\sum_{k\in\N_{\geq 2}}(k-1)\abs{\mu_n}(K_{n_{k-1}}^c)\leq\sum_{k\in\N}\frac{1}{k^2},$$
    thus $V$ is a tightness function to $\folge{\mu}{n}$ since $\sup_{n\in\N}\intx V\dd\abs{\mu_n}\leq\frac{\pi^2}{6}<\infty$.
\end{proof}

\begin{corollary}
\label{cor:tightness_function_big}
    $\folge{\mu}{n}$ is uniformly tight and uniformly bounded in variation if and only if there exists some tightness function $V$ to $\folge{\mu}{n}$ such that $V\geq 1$.
\end{corollary}
\begin{proof}
    Use \Cref{lemma:tightnessfunction} and set $V'\coloneqq V+1$.
\end{proof}


Using tightness functions as weights for the Wasserstein-norms, we can characterize weak convergence by convergence in these weighted Wasserstein norms only.
\begin{theorem}
\label{theo:weaknormable}
The following are equivalent:
\begin{enumerate}
    \item  $\mu_n$ converges to $\mu$  weakly.
    \item There exists some tightness function $V$ to $\folge\mu n$ with $V\geq 1$ such that for all $\varphi\in D$

        \begin{equation}
        \label{eq:weakconvnorms1}\lim_{n\toinf}\sup_{\substack{f\in C^\varphi(X)\\\norm{f}_\varphi\leq 1\\\norm{f}_\infty\leq 1}}\abs{\intx fV\dd(\mu-\mu_n)}=0.
    \end{equation}
    \item There exists some tightness function $V$ to $\folge\mu n$ with $V\geq 1$ such that for all $\varphi\in D$

        \begin{equation}
        \label{eq:weakconvnorms2}\lim_{n\toinf}\sup_{\substack{f\in C_c^\varphi(X)\\\norm{f}_\varphi\leq 1\\\norm{f}_\infty\leq 1}}\abs{\intx fV\dd(\mu-\mu_n)}=0.
    \end{equation}
    \item There exists some tightness function $V$ to $\folge\mu n$ with $V\geq 1$ such that for all $f\in C_c(X)$

        \begin{equation}
        \label{eq:weakconvnorms3}\lim_{n\toinf}\abs{\intx fV\dd(\mu-\mu_n)}=0.
    \end{equation}
\end{enumerate}
\end{theorem}
\begin{proof}
    $(i)\ra(ii)$: Assume that $\mu_n$ converges weakly to $\mu$. 
    Then the sequence must be uniformly tight by Prokhorov's theorem (or \Cref{cor:main_weak2}) and uniformly bounded in variation by \Cref{lemma:vaguebounded}, hence there exists some tightness function $U\geq 1$ to $\folge{\mu}{n}$ as in \Cref{cor:tightness_function_big}.
    But then $V\coloneqq\sqrt{U}$ is a tightness function to $\folge{\mu}{n}$ with $V\geq1$ as well, since $\{V\leq a\}=\{U\leq a^2\}$ and $\intx V\dd\abs\mu_n\leq\intx U\dd\abs\mu_n$. Since $V$ is also a tightness function to the sequence $\left(V\mu_n\right)_{n\in\N}$, this sequence is uniformly bounded in total variation and uniformly tight as well, hence it is weakly relatively compact by Prokhorov's theorem. Thus for each subsequence there exists a further subsequence $\left(V\mu_{n_k}\right)_{k\in\N}$ which converges weakly, and hence also vaguely to some signed measure $\mu_0$. Let $f\in C_c(X)$, then also $fV\in C_c(X)$ and hence
    $$\lim_{n\toinf}\intx fV\dd\mu_n=\intx fV\dd\mu$$
    as $\mu_n$ converges weakly to $\mu$. This shows that $\mu_0=V\mu$, as the weak limit of $\left(V\mu_n\right)_{n\in\N}$ is unique and identical to the vague limit.
    It follows that $V\mu_n$ converges weakly to $V\mu$, since so does each subsequence of $\folge{V\mu} n$. \Cref{eq:weakconvnorms1} then follows from \Cref{lemma:locunifvague}.

    That $(ii)$ implies $(iii)$ and $(iii)$ implies $(iv)$ is clear.

   $(iv)\Ra (i)$: Assume that $(iv)$ holds. Let $f\in C_c(X)$. Then also $\frac{f}{V}\in C_c(X)$, hence
   $$\lim_{n\toinf}\intx f\dd\mu_n=\lim_{n\toinf}\intx\frac{f}{V}V\dd\mu_n=\intx \frac{f}{V}V\dd\mu=\intx f\dd\mu,$$
   i.e. $\mu_n$ converges vaguely to $\mu$. But due to the existence of $V$, the sequence is uniformly tight and uniformly bounded in variation and hence by Prokhorov's lemma weakly relatively compact. Again, this implies that each subsequence contains a weakly converging subsequence. Due to the vague convergence of the entire sequence to $\mu$, each such subsequence must converge weakly to $\mu$. Since each subsequence contains a subsequence converging weakly to $\mu$, it follows that $\mu_n$ converges weakly to $\mu$.
\end{proof}

\begin{remark}
\label{rem:vaguenotmetrizable}
  \begin{enumerate}
    \item Since the tightness function $V$ in \Cref{theo:weaknormable} was chosen to be nonzero everywhere, the mappings $\mu\mapsto\norm\mu_\varphi^V\coloneqq\norm{V\mu}_\varphi$ are norms, and \Cref{theo:weaknormable} states that a sequence of signed measures converges weakly if and only if there exists some tightness function $V\geq 1$ to $\folge{\mu}{n}$ such that $\mu_n$ converges to $\mu$ in $\norm{\cdot}_\varphi^V$ for all $\varphi\in D$.
    \item If $X$ is compact, then each sequence is trivially tight and hence weak convergence is equivalent to vague convergence. If $X$ is such that there exists a sequence $\folge{x}{n}$ in $X$ such that each compact set in $X$ contains only finitely many of the points $x_n$, for example if $(X,\rho)$ is unbounded, then a similar statement with a different family of norms cannot hold for vague convergence. The reason is that then for any norm on measures on $X$ there exists a sequence of measures that converges vaguely, but not in that norm, for example $\mu_n=n\delta_{x_n}/\norm{\delta_{x_n}}$.
\end{enumerate}
\end{remark}

\section*{Acknowledgement}
I sincerely thank Professor Alexander Lindner for his invaluable guidance and support.
\appendix



\bibliographystyle{abbrv}

\begingroup
\let\clearpage\relax
{\small \bibliography{bibliography}}
\endgroup

\end{document}